\newif\ifelsevierpreprint
\IfFileExists{elsarticle.cls}{\elsevierpreprinttrue}{}
\ifelsevierpreprint
  \documentclass[preprint,11pt,1p,nopreprintline]{elsarticle}
\else
  \documentclass[11pt]{article}
  \usepackage[margin=1in]{geometry}
\fi

\usepackage{longtable,caption,multirow,array}
\usepackage{amsmath,amssymb,amsthm,amsopn,amsfonts,mathrsfs,amsbsy,amscd}
\usepackage[colorlinks=true,linkcolor=blue,citecolor=blue]{hyperref}
\theoremstyle{plain}
\newtheorem{theorem}{Theorem}[section]
\newtheorem{proposition}[theorem]{Proposition}
\newtheorem{lemma}[theorem]{Lemma}

\theoremstyle{definition}

\newtheorem*{question}{Question}
\newtheorem{remark}[theorem]{Remark}

\newcommand{\ro}{\circ}

\newcommand{\rel}{\mathbb{R}}
\newcommand{\nat}{\mathbb{N}}

\newcommand{\w}{\omega}
\newcommand{\et}{\quad \textnormal{and}\quad}

\newcommand{\el}{\operatorname{L}}

\newcommand{\g}{\mathfrak{g}}
\newcommand{\ai}{\mathfrak{a}}

\newcommand{\ad}{\operatorname{ad}}
\newcommand{\Span}{\operatorname{span}}

\newcommand{\ls}{\operatorname{L}^\mathbf{s}}
\newcommand{\rs}{\operatorname{R}^\mathbf{s}}
\newcommand{\lc}{\operatorname{L}^\mathbf{c}}

\newcommand{\LS}{\operatorname{L}}
\newcommand{\RS}{\operatorname{R}}

\numberwithin{equation}{section}
\newcommand{\lb}{\operatorname{L}^\bullet}

\newcommand{\gl}{\mathfrak{gl}}
\newcommand{\cro}{[\,\cdot\,,\cdot\,]}
\newcommand{\s}{\mathrm{s}}
\newcommand{\cott}{\mathfrak{cot}}

\newcommand{\R}{\mathbb R}

\newcommand{\N}{\mathfrak n}

\date{}

\begin{document}
\ifelsevierpreprint
  \begin{frontmatter}
\fi
\title{A sharp nilpotency bound for flat symplectic Lie algebras}
\author[maist,nursing]{Charif Bourzik}
\ead{bourzikcharif@gmail.com}
\author[maist]{Othmane Dani}
\ead{othmanedani@gmail.com}
\author[maist]{Mehdi Nabil}
\ead{mehdi1nabil@gmail.com}
\author[maist]{Abdelhak Abouqateb}
\ead{a.abouqateb@uca.ma}
\address[maist]{MAIST Laboratory, Faculty of Sciences and Technologies,
	Cadi Ayyad University, B.P. 549 Gueliz, 40000 Marrakesh, Morocco}
\address[nursing]{Higher Institute of Nursing and Health Techniques,
	Marrakesh, Morocco}
\ifelsevierpreprint\else\author{}\maketitle\fi

\begin{abstract}
A symplectic Lie algebra $(\g,\cro,\w)$ is called \textit{flat} if its \textit{natural symplectic product} is left-symmetric. In this paper, we prove that every flat symplectic Lie algebra has nilpotency class at most four. Moreover, we characterize flatness for split cotangent extensions of left-symmetric algebras. Finally, using this characterization, we construct an explicit $18$-dimensional example whose nilpotency class is exactly four, showing that the bound is sharp.
\end{abstract}
  \end{frontmatter}
  \thispagestyle{empty}

\hypersetup{pdftitle={A sharp nilpotency bound for flat symplectic Lie algebras}}
\section{Introduction and our main result}\label{sec:intro}

A \textit{left-symmetric} algebra (see \cite{Bur}) is a vector space $\g$ endowed with a product "$\,\cdot\,$" satisfying the following identity:
\begin{equation*}
(x\cdot y)\cdot z-x\cdot (y\cdot z)=(y\cdot x)\cdot z-y\cdot (x\cdot z).
\end{equation*}
It is well known that any left-symmetric algebra $(\g\,,\cdot)$ gives rise to a Lie algebra $(\g,\cro)$, where $[x,y]:=x\cdot y-y\cdot x$. The fact that "$\,\cdot\,$" is left-symmetric is equivalent to that $\el:\g\to\gl(\g),\,x\mapsto\el_x:\,y\mapsto x\cdot y$ is a linear representation, i.e., 
\begin{equation}\label{eq:flat}
\big[\LS_x,\LS_y\big](z)=\LS_{[x,y]}(z),\qquad\forall\,x,y,z\in\g.
\end{equation}

A \textit{symplectic} Lie algebra $(\g,\cro,\w)$ is a Lie algebra $(\g,\cro)$ endowed with a symplectic form $\w$, meaning a nondegenerate, skew-symmetric bilinear form $\omega:\mathfrak{g}\times\mathfrak{g}\to{\mathbb{R}}$ such that: 
\begin{equation}\label{cocy}
\w([x,y],z)=\w([x,z],y)+\w(x,[y,z]),\qquad\forall\,x,y,z\in\g. 
\end{equation}
Any symplectic Lie algebra $(\g,\cro,\w)$ has a (canonical) left-symmetric product (e.g. \cite{BC,MR}). More precisely, it is easy to check that the bilinear map $\LS:\g\times\g\to\g,\,(x,y)\mapsto \LS_x(y):=x\cdot y$ defined by:
\begin{equation}\label{LS1}
	\w\,\big(x\cdot y,z\big):=-\,\w\,\big(y,[x,z]\big)
\end{equation}
is a left-symmetric product on $\g$ which is Lie admissible, meaning that $x\cdot y- y\cdot x=[x,y]$. Note that, this equality can be written as $\LS_x-\RS_x=\ad_x$, where $\RS_x:\g\to\g,\,y\mapsto y\cdot x$ and $\ad_x:\g\to\g,\,y\mapsto [x,y]$.\vspace{2mm}

The \textit{natural symplectic product} of a symplectic Lie algebra $(\g,\cro,\w)$ is the bilinear map $\ls:\g\times\g\to\g,\,(x,y)\mapsto \ls_x(y):=x\star y$ given by (cf. \cite{AbD2,BB}):
\begin{equation}\label{LSS}
	x\star y:=\tfrac{1}{3}\Big\{\LS_x(y)+[x,y]\Big\},
\end{equation}
where $\LS:\g\times\g\to\g$ denotes the left-symmetric product of $(\g,\cro,\w)$ defined in \eqref{LS1}. The natural symplectic product "$\,\star\,$" is Lie admissible, i.e.,
\begin{equation}\label{TorsFre01}
\ls_x-\rs_x=\ad_x,
\end{equation}
where $\rs_x(y):=y\star x$, and satisfies:
\begin{equation}\label{skew}
\w\big(\ls_x(y),z\big)=-\,\w\big(y,\ls_x(z)\big).
\end{equation}
The symplectic Lie algebra $(\g,\cro,\w)$ is called \textit{flat} if $(\g,\star)$ is a left-symmetric algebra (see \cite{ABDarch,ABDint,BEL}). From a Lie-theoretic perspective, symplectic Lie algebras are in one-to-one correspondence with simply connected Lie groups endowed with left-invariant symplectic differential forms. Moreover, the natural symplectic product associated with a symplectic Lie algebra induces a natural left-invariant symplectic connection on the corresponding Lie group, that is, a connection which is torsion-free and preserves the symplectic form. In addition, the natural symplectic connection is flat (i.e., its curvature tensor vanishes) if and only if the symplectic Lie algebra is flat (e.g. \cite{ABDint,BEL}).\vspace{2mm}

Recently, several contributions have been made to the study of flat symplectic Lie algebras. For example, it was shown in \cite{ABDint} that an almost-abelian or Novikov symplectic Lie algebra is flat if and only if it is 2-step nilpotent. Moreover, in \cite{ABDarch}, the flatness of 2-step nilpotent symplectic Lie algebras was completely characterized in terms of the associativity of the canonical left-symmetric product. On the other hand, as the above results might suggest, all the symplectic Lie algebras considered so far are nilpotent. This is not merely a consequence of the particular classes under consideration. Indeed, it was proved in \cite{BEL}, using the double extension procedure, that every flat symplectic Lie algebra is necessarily nilpotent. Furthermore, the examples constructed in dimensions up to six have nilpotency class at most three. These results lead to the following natural question: 

\begin{question}
Given a flat symplectic Lie algebra $(\g,\cro,\w)$ of nilpotency class $k\in\nat$, how large can $k$ be? In particular, is the nilpotency class of flat symplectic Lie algebras bounded?
\end{question}

Our main result gives a complete answer to this question:

\begin{theorem}\label{thm:main}
Let $(\g,\cro,\omega)$ be a flat symplectic Lie algebra. Then, $(\g,\cro)$ is at most $4$-step nilpotent. Moreover, there exists an $18$-dimensional example with elements $x,y$ such that $\ad_x^3 (y)\ne0$.
\end{theorem}

The paper is organized as follows: In Section \ref{sec:identities}, we establish some preliminary results (Lemma \ref{lema1}, Proposition \ref{prop:quartic}, and Lemma \ref{lem:layers}), which are then used to prove the first part of our main result, namely Theorem \ref{mainp1}. In Section \ref{sec:criterion}, we introduce the split cotangent extension of a left-symmetric algebra (Lemma \ref{lemsymextens}), and establish a criterion for its flatness (Theorem \ref{prop:criterion}). Finally, in Section \ref{sec:small}, we use Theorem \ref{prop:criterion} to construct an explicit $18$-dimensional flat symplectic Lie algebra of nilpotency class equal to four.\vspace{3mm}

All vector spaces, algebras, etc. in this paper are finite dimensional and will be over the field of real numbers $\rel$.

\section{Identities for the anti-commutator of the natural symplectic product $\ls$ and their consequences}\label{sec:identities}

In what follows, $(\g,\cro,\w)$ will be a flat symplectic Lie algebra, $\LS:\g\times\g\to\g$ denotes its canonical left-symmetric product as defined by \eqref{LS1}, and $\ls:\g\times\g\to\g$ (also "$\,\star\,$") denotes its natural symplectic product given by \eqref{LSS}. We denote by $\lb:\g\times\g\to\g$ (also "$\,\bullet\,$") the anti-commutator of the natural symplectic product, meaning:
\begin{equation}\label{com}
\lb_x(y)\,=\,x\bullet y\,:=\,x\star y+y\star x\,=\,2\ls_x(y)-\ad_x(y),
\end{equation}
for any $x,y\in\g$, where the last equality follows from the fact that $\ls$ is Lie admissible. Additionally, we define $\g^2_\bullet:=\Span_\rel\{x\bullet y\,|\,\,x,y\in\g\}$, and since "$\,\bullet\,$" is commutative, we put:
\begin{equation*}
x^2:=x\bullet x,\et x^{k+1}:=x^k\bullet x=x\bullet x^k,
\end{equation*}
for any $k\geqslant 2$ and $x\in\g$. Finally, for any vector subspace $\mathfrak{m}\subseteq\g$, we denote by $\mathfrak{m}^\perp$ the \textit{symplectic complement} of $\mathfrak{m}$, defined as $\mathfrak{m}^\perp:=\left\{x\in\g\,|\,\,\w(x,y)=0,\,\,\forall\,y\in\mathfrak{m}\right\}$.\vspace{2mm}

Let us start with the following useful lemma:

\begin{lemma}\label{lema1}
For a flat symplectic Lie algebra $(\g,\cro,\w)$, the following assertions hold:
\begin{enumerate}
\item[$1.$] For any $x,y,z\in\g$, we have:
\begin{equation}\label{eq:pairing}
\w\big(\lb_x(y),z\big)=\w\big(y,\ls_z(x)\big);
\end{equation}
\item[$2.$] For any $x,y,z\in\g$, we have:
\begin{equation}\label{eq:Haction}
\LS_x\big(y\bullet z\big)=\ls_x(y)\bullet z+y\bullet\ls_x(z);
\end{equation}
\item[$3.$] For any $x,y,z\in\g$, we have:
\begin{equation}\label{eq:double}
\big[[x,y],z\big]=-3\big[\lb_x,\lb_y\big](z)\,=\,-3\big(x\bullet(y\bullet z)-y\bullet(x\bullet z)\big);
\end{equation}
\item[$4.$] For any $x,y,z\in\g$, we have:
\begin{equation}\label{eq:mixed}
\big[x,y\bullet z\big]=[x,y]\bullet z+y\bullet[x,z]+(x\bullet y)\bullet z+y\bullet(x\bullet z)-3x\bullet(y\bullet z);
\end{equation}
\item[$5.$] For any $z\in\g$, we have:
\begin{equation}\label{lem:powers}
z^2\bullet z^2\,=\,z^4\,=\,\big[z^3,z\big]\,=\,0.
\end{equation}
\end{enumerate}
\end{lemma}

\begin{proof}
Let $x,y,z\in\g$. We compute:
\begin{eqnarray*}
\w\big(\lb_x(y),z\big)&\overset{\eqref{com}}{=}&2\,\w\big(\ls_x(y,z)\big)-\w([x,y],z)\\
&\overset{\eqref{LSS}}{=}&\tfrac{2}{3}\,\w\big(\LS_x(y),z\big)-\tfrac{1}{3}\,\w([x,y],z)\\
&\overset{\eqref{LS1}}{=}&-\tfrac{2}{3}\,\w(y,[x,z])-\tfrac{1}{3}\,\w([x,y],z)\\
&\overset{\eqref{cocy}}{=}&\tfrac{1}{3}\,\w([x,z],y)+\tfrac{1}{3}\,\w(x,[z,y])\\
&=&-\w\big(\ls_z(x),y\big).
\end{eqnarray*}
To prove \eqref{eq:Haction}, we have:
\begin{eqnarray*}
\w\big(\el_x(y\bullet z),z'\big)&=&\w(y\bullet z,[x,z'])\\
&\overset{\eqref{eq:pairing}}{=}&-\,\w\big(z,\ls_{[x,z']}(y)\big)\\
&\overset{\eqref{eq:flat}}{=}&-\,\w\big(z,\big[\ls_x,\ls_{z'}\big](y)\big)\\
&\overset{\eqref{skew}}{=}&\w\big(\ls_x(z),\ls_{z'}(y)\big)+\w\big(z,\ls_{z'}\ro\ls_x(y)\big)\\
&=&\w\big(y\bullet\ls_x(z),z'\big)+\w\big(\ls_x(y)\bullet z,z'\big),
\end{eqnarray*}
for any $z'\in\g$, and hence one can conclude using the nondegeneracy of $\w$. For the third assertion, using $\LS_y=\ls_y+\lb_y$, we compute:
\begin{eqnarray*}
\big[\lb_x,\lb_y\big]&\overset{\eqref{com}}{=}&2\big[\ls_x,\el_y\big]-2\big[\ls_x,\ls_y\big]-\big[\ad_x,\el_y\big]+\big[\ad_x,\ls_y\big]\\
&\overset{\eqref{LSS}}{=}&\tfrac{2}{3}\big[\el_x,\el_y\big]-2\big[\ls_x,\ls_y\big]+\tfrac{1}{3}\ad_{[x,y]}\\
&\overset{\eqref{eq:flat}}{=}&\tfrac{2}{3}\el_{[x,y]}-2\ls_{[x,y]}+\tfrac{1}{3}\ad_{[x,y]}\\
&=&-\tfrac{1}{3}\ad_{[x,y]}.
\end{eqnarray*}
Evaluation at $z$ proves \eqref{eq:double}.  For the fourth assertion, substituting $\el_x=\tfrac{1}{2}\ad_x+\tfrac{3}{2}\lb_x$ and $\ls_x=\tfrac{1}{2}\ad_x+\tfrac{1}{2}\lb_x$ in \eqref{eq:Haction} yields \eqref{eq:mixed}. For the last assertion, substituting the triple $(z,z,z)$ in \eqref{eq:mixed} we get  $[z,z^2]=-z^3$, and in particular $[[z,z^2],z]=[z,z^3]$. Apply \eqref{eq:double} to $(z,z^2,z)$ and \eqref{eq:mixed} to
$(z,z,z^2)$, one can deduce that:
\[
\big[z,z^3\big]=3\,z^2\bullet z^2-3z^4,\qquad
\big[z,z^3\big]=z^2\bullet z^2-3z^4.
\]
Thus, $z^2\bullet z^2=0$. Finally, \eqref{eq:mixed} for the triple $(z^2,z,z)$ gives 
$$0\,=\,\big[z^2,z^2\big]\,=\,4z^4-3\,z^2\bullet z^2.$$
Hence, $z^4=0$, and therefore $[z,z^3]=0$.
\end{proof}

The next proposition establishes that the restriction of the commutative product "$\,\bullet\,$" to $\g^2_\bullet$ is trivial.

\begin{proposition}\label{prop:quartic}
For a flat symplectic Lie algebra $(\g,\cro,\w)$, we have $\g^2_\bullet\bullet\g^2_\bullet=\{0\}$, or equivalently, the following holds:
\begin{equation}\label{com=0}
(x\bullet y)\bullet (z\bullet z')\,=\,0,
\end{equation}
for all $x,y,z,z'\in\g$.
\end{proposition}

\begin{proof}
Since "$\,\bullet\,$" is commutative, by polarization one can easily check that $\g^2_\bullet=\Span_\rel\{x^2\,|\,\,x\in\g\}$. So, to prove \eqref{com=0} it suffices to establish that $x^2\bullet y^2=0$ for any $x,y\in\g$. For $x,y\in\g$, define:
\begin{equation*}
\left\{
\begin{array}{r c l}\vspace{2mm}
\s_1(x,y)&=&x\bullet(x\bullet y^2)+y\bullet(y\bullet x^2);\\\vspace{2mm}
\s_2(x,y)&=&x\bullet\Big(y\bullet(x\bullet y)\Big)+y\bullet\Big(x\bullet(y\bullet x)\Big);\\\vspace{2mm}
\s_3(x,y)&=&\big[x\bullet y^2,x\big]+\big[y\bullet x^2,y\big];\\
\s_4(x,y)&=&\Big[x\bullet(x\bullet y),y\Big]+\Big[y\bullet(y\bullet x),x\Big].
\end{array}
\right.
\end{equation*}
For $t\in\rel$, substitute $z_t:=x+ty$ into $z_t^4=0$ and $[z^3_t,z_t]=0$ from \eqref{lem:powers}. Using $z_t^3=x^3+t\, y\bullet x^2+2t\,x\bullet(x\bullet y)+2t^2y\bullet(x\bullet y)+t^2x\bullet y^2+t^3y^3$, the coefficients of $t^2$ give:
\begin{equation}\label{s1s2}
\s_1(x,y)+2\s_2(x,y)=0,\quad\et\quad \s_3(x,y)+2\s_4(x,y)=0.
\end{equation}
We claim that $\s_3(x,y)=\s_4(x,y)=0$. Indeed, Jacobi identity gives:
\begin{equation*}
\Big[\big[[x,y],y\big],x\Big]+\Big[\big[[y,x],x\big],y\Big]\,=\,\big[[x,y],[y,x]\big]\,=\,0.
\end{equation*}
By \eqref{eq:double}, we have $[[x,y],y]=-3\big(x\bullet y^2-y\bullet (x\bullet y)\big)$. Similarly, interchanging $x$ and $y$ we get an analogous expression for $[[y,x],x]$. Substituting these expressions into the preceding equality, we obtain that $\s_3(x,y)-\s_4(x,y)=0$. It follows from \eqref{s1s2} that $\s_3(x,y)=\s_4(x,y)=0$. Next apply \eqref{eq:double} to $(x,y,[x,y])$, we conclude that $x\bullet(y\bullet[x,y])=y\bullet(x\bullet[x,y])$. On the other hand, \eqref{eq:mixed} gives $[x,y^2]=2\,y\bullet[x,y]+2\,y\bullet (x\bullet y)-3\,x\bullet y^2$. Multiplying both sides on the left by $x$ with respect to "$\,\bullet\,$", then interchanging $x$ and $y$ and adding the resulting identities, we obtain that:
\begin{equation}\label{xv1}
x\bullet\big[x,y^2\big]+y\bullet\big[y,x^2\big]\,=\,2\s_2(x,y)-3\s_1(x,y)\,\overset{\eqref{s1s2}}{=}\,-4\s_1(x,y).
\end{equation}
Let us now determine $x^2\bullet y^2$. On one hand, substituting $(y^2,x,x)$ into \eqref{eq:mixed} yields $[y^2,x^2]=-2\,x\bullet[x,y^2]+2\,x\bullet(x\bullet y^2)-3\,x^2\bullet y^2$. Therefore, interchanging $x$ and $y$ and adding the two resulting expressions, we get that:
\begin{equation}\label{avx1}
0\,=\,\big[y^2,x^2\big]+\big[x^2,y^2\big]\,\overset{\eqref{xv1}}{=}\,10\s_1(x,y)-6\,x^2\bullet y^2.
\end{equation}
On the other hand, substituting $(x,x,y^2)$ into \eqref{eq:mixed} yields $[x,x\bullet y^2]=x\bullet[x,y^2]+x^2\bullet y^2-2\,x\bullet(x\bullet y^2).$ Thus, interchanging $x$ and $y$ and summing the two resulting identities, we obtain that:
\begin{equation}\label{avx2}
0\,=\,-\s_3(x,y)\,=\,\big[x,x\bullet y^2\big]+\big[y,y\bullet x^2\big]\,=\,-6\s_1(x,y)+2\,x^2\bullet y^2.
\end{equation}
Combining \eqref{avx1} with \eqref{avx2}, we conclude that $x^2\bullet y^2=\s_1(x,y)=0$, which finishes the proof.
\end{proof}

Let $\N:=\left(\g^2_\bullet\right)^\perp$ and let $\ai:=\N\cap \g^2_\bullet$ be the radical of the restriction of $\w$ to $\g^2_\bullet$. It is clear from \eqref{eq:pairing} that $\N=\big\{x\in\g\,|\,\,\ls_x=0\big\}$. In particular, $\N$ is an ideal of $(\g,\cro)$, since it is the kernel of the linear representation $\ls:\g\to\gl(\g),\,x\mapsto\ls_x$. Furthermore, we have:

\begin{lemma}\label{lem:layers}
For a flat symplectic Lie algebra, the following assertions hold:
\begin{enumerate}
\item[$1.$] $\g^2_\bullet$ is an ideal of $(\g,\cro)$. Moreover, $\lb_x(\g^2_\bullet)\subset\g^2_\bullet$, and $\ls_x(\g^2_\bullet)\subset\g^2_\bullet$, for any $x\in\g$;
\item[$2.$] $\ai$ is an ideal of $(\g,\cro)$. In addition, $\lb_x(\ai)\subset\ai$, and $\ls_x(\ai)\subset\ai$, for any $x\in\g$;
\item[$3.$] For any $x\in\g$, we have:
\begin{equation}\label{lem=rest}
\ls_x(\g^2_\bullet)\subset \ai,\qquad \ad_{x|\ai}=\lb_{x|\ai},\quad\et\quad \overline{\ad}_{x}=-\overline{\lb_x},
\end{equation}
where $\overline{\ad}_x:\g^2_\bullet/\ai\to\g^2_\bullet/\ai,\,u+\ai\mapsto[x,u]+\ai\,$ and $\,\overline{\lb_x}:\g^2_\bullet/\ai\to\g^2_\bullet/\ai,\,u+\ai\mapsto x\bullet u+\ai$. In particular, $[\g^2_\bullet,\g^2_\bullet]\subset\ai$ and $[\g^2_\bullet,\ai]=\{0\}$.
\end{enumerate}
\end{lemma}

\begin{proof}
For the first assertion, it is clear that $\lb_x(\g^2_\bullet)\subset\g^2_\bullet$. Thus, using \eqref{eq:mixed}, one can deduce that $\g^2_\bullet$ is an ideal of $(\g,\cro)$. Further, the inclusion $\ls_x(\g^2_\bullet)\subset\g^2_\bullet$ follows from \eqref{com}. For the second assertion, since both $\g^2_\bullet$ and $\N$ are ideals of $(\g,\cro)$, $\ai$ is also an ideal of $(\g,\cro)$. In addition, for any $a\in\ai$, we have:
\begin{equation}\label{lsloadeq}
[x,a]\overset{\eqref{TorsFre01}}{=}\ls_x(a)-\underbrace{\ls_a(x)}_{=0}\,=\,\ls_x(a).
\end{equation}
By \eqref{com}, we also have $\lb_x(a)=\ls_x(a)$. Hence, all three operators $\ad_x,\,\lb_x,\,\ls_x$ agree on $\ai$ and preserve it. For the last assertion, combining \eqref{eq:pairing} with \eqref{com=0}, we have $\ls_x(\g^2_\bullet)\subset\N$, and therefore, the inclusion $\ls_x(\g^2_\bullet)\subset \ai$ follows. In particular, since $\ls$ is Lie admissible, i.e., "$\,\star\,$" satisfies \eqref{TorsFre01}, we can conclude that $[\g^2_\bullet,\g^2_\bullet]\subset\ai$. Moreover, the equality $\ad_{x|\ai}=\lb_{x|\ai}$ can be deduced from \eqref{lsloadeq}. On the other hand, for any $u\in\g^2_\bullet$, we have:
\begin{equation*}
-\,x\bullet u\overset{\eqref{com}}{=}[x,u]-2\,\underbrace{\ls_x(u)}_{\in\ai}.
\end{equation*}
This proves that $\overline{\ad}_{x}=-\overline{\lb_x}$. Finally, using the fact that "$\,\star\,$" is Lie admissible and \eqref{com=0}, one can easily deduce that $[\g^2_\bullet,\ai]=\{0\}$.
\end{proof}

Now, we are in position to proof the first part of our main result. Recall that, the lower central series of $(\g,\cro)$ are defined inductively by:
\begin{equation*}
\mathcal{C}^0(\g):=\g\quad\et\quad \mathcal{C}^{m+1}(\g):=\big[\g,\mathcal{C}^m(\g)\big].
\end{equation*}
The Lie algebra $(\g,\cro)$ is called \textit{$k$-step nilpotent} if $\mathcal{C}^{k}(\g)=\{0\}$. If $k$ is minimal with
this property, then it is called the \textit{nilpotency class} of $(\g,\cro)$. The first part of our main result follows from the following theorem:

\begin{theorem}\label{mainp1}
Let $(\g,\cro,\w)$ be a flat symplectic Lie algebra. Then, $(\g,\cro)$ is $4$-step nilpotent, meaning that $\mathcal{C}^{4}(\g)=\{0\}$.
\end{theorem}

\begin{proof}
First, let us show that 
\begin{equation}\label{eq:twoM}
\lb_y\ro\lb_z(\ai)=\{0\},\quad\et\quad\lb_y\ro\lb_z(\g^2_\bullet)\subset\ai,
\end{equation}
for any $y,z\in\g$. In fact, take $u\in\g^2_\bullet$, then substituting $(y,u,z)$ in \eqref{eq:double}, we obtain that:
\begin{equation}\label{eq:AA}
\ad_z\ro\ad_y(u)=-[[y,u],z]=3\lb_y\ro\lb_z(u).
\end{equation}
If $u\in\ai$, then \eqref{lem=rest} with \eqref{eq:AA} gives that $\lb_z\ro\lb_y(u)=3\lb_y\ro\lb_z(u)$. Interchanging \(y\) and \(z\), we also obtain that $\lb_y\ro\lb_z(u)=3\lb_z\ro\lb_y(u)$. Combining the two identities gives $\lb_y\ro\lb_z(u)=9\lb_y\ro\lb_z(u)$, and therefore $\lb_y\ro\lb_z(u)=0$. Now consider the the induced operators on the quotient space $\g^2_\bullet/\ai$. By  \eqref{lem=rest}, one can easily see that \eqref{eq:AA}, considered on this quotient space, becomes:
\begin{equation*}
\overline{\lb_z}\ro\overline{\lb_y}=\left(-\overline{\lb_z}\right)\ro\left(-\overline{\lb_y}\right)=\overline{\ad}_{z}\ro\overline{\ad}_{y}=3\,\overline{\lb_y}\ro\overline{\lb_z}.
\end{equation*}
An analogous argument to the one used above shows that $\overline{\lb_y}\ro\overline{\lb_z}:\g^2_\bullet/\ai\to\g^2_\bullet/\ai$ vanishes, which means $\lb_y\ro\lb_z(\g^2_\bullet)\subset\ai$. We claim that $\lb_x\ro\lb_y\ro\lb_z(\g^2_\bullet)=\{0\}$ for any $x,y,z\in\g$. Indeed, for $u\in\g^2_\bullet$, compute $\ad_x\ro\ad_z\ro\ad_y(u)$ by grouping first the right pair and then the left pair. For the right pair, the second inclusion in \eqref{eq:twoM}, gives that:
\begin{equation}\label{r1}
\ad_x\Big(\ad_z\ro\ad_y(u)\Big)\overset{\eqref{eq:AA}}{=}3\ad_x \Big(\lb_y\ro\lb_z(u)\Big)\overset{\eqref{lem=rest}}{=}3\lb_x\ro\lb_y\ro\lb_z(u).
\end{equation}
For the left pair, since $\ad_y(u)\in\g^2_\bullet$, the first equality in \eqref{eq:twoM} yields that:
\begin{eqnarray}
\Big(\ad_x\ro\ad_z\Big)\big(\ad_y(u)\big)&\overset{\eqref{eq:AA}}{=}&3\lb_z\ro\lb_x\big(\ad_y(u)\big)\nonumber\\
&\overset{\eqref{com}}{=}&3\lb_z\ro\lb_x\Big(-\lb_y(u)+2\ls_y(u)\Big)\nonumber\\
&\overset{\eqref{lem=rest}}{=}&-3\lb_z\ro\lb_x\ro\lb_y(u).\label{r2}
\end{eqnarray}
Comparing \eqref{r1} with \eqref{r2} we obtain that:
\begin{equation*}
\lb_x\ro\lb_y\ro\lb_z(u)=-\lb_z\ro\lb_x\ro\lb_y(u).
\end{equation*}
Thus, by a cyclic permutation, we have:
\begin{equation*}
\lb_x\ro\lb_y\ro\lb_z(u)=-\lb_z\ro\lb_x\ro\lb_y(u)=\lb_y\ro\lb_z\ro\lb_x(u)=-\lb_x\ro\lb_y\ro\lb_z(u).
\end{equation*}
As a result, $\lb_x\ro\lb_y\ro\lb_z(u)=0$. Now, we can easily establish that $\mathcal{C}^4(\g)=\{0\}$. Since $\mathcal{C}^2(\g)$ is spanned by $u_{x,y,z}:=[[x,y],z]$, for $x,y,z\in\g$, and it follows from \eqref{eq:double} that $u_{x,y,z}\in\lb_x(\g^2_\bullet)+\lb_y(\g^2_\bullet)\subset\g^2_\bullet$. Therefore, for any $z',z''\in\g$, we have:
\begin{equation*}
\Big[z'',\big[z',u_{x,y,z}\big]\Big]=\,\ad_{z''}\ro\ad_{z'}\big(u_{x,y,z}\big)\overset{\eqref{eq:AA}}{=}3\lb_{z'}\ro\lb_{z''}\big(u_{x,y,z}\big)=0,
\end{equation*}
which finishes the proof, since $\mathcal{C}^4(\g)$ is spanned by $\big[z'',[z',u_{x,y,z}]\big]$.
\end{proof}

\section{Flatness for split cotangent extensions of left-symmetric algebras}\label{sec:criterion}

In this section, we provide a necessary and a sufficient condition for the split cotangent extension of a left-symmetric algebra to be flat.\vspace{2mm}

Let $(\g,\cdot)$ be a left-symmetric algebra, and for any $x\in\g$, consider the linear endomorphisms $\LS_x:\g\to\g$, and $\RS_x:\g\to\g$ defined by $\LS_x(y):=x\cdot y$ and $\RS_x(y):=y\cdot x$. Further, denote by $\lc:\g\times\g\to\g$ (also "$\,\bullet\,$") the anti-commutator of "$\,\cdot\,$", meaning $\lc_x(y)=x\bullet y:=x\cdot y+y\cdot x$, and set $\Gamma_x:=\el_x+\lc_x$. Recall that, $(\g,\cro)$ forms a Lie algebra, where
\begin{equation}\label{comutato}
	[x,y]:=x\cdot y-y\cdot x,\qquad\forall\,x,y\in\g.
\end{equation}
From here on, for any linear endomorphism $F\in\gl(\g)$, $F^*\in\gl(\g^*)$ denotes the ordinary transpose on the dual vector space $\g^*$, i.e., $F^*(\alpha)=-F\ro\alpha$.\vspace{2mm}

Consider the vector space $\cott(\g):=\g\times\g^*$, endowed with the following skew-symmetric product:
\begin{equation*}\label{Licot}
	\Big[(x,\alpha),(y,\beta)\Big]_{\cott}:=\Big([x,y],\Gamma^*_x(\beta)-\Gamma^*_y(\alpha)\Big),
\end{equation*}
for any $(x,\alpha),(y,\beta)\in\cott(\g)$, and the following nondegenerate, skew-symmetric bilinear form:
\begin{equation*}\label{Sympcot}
	\w_\cott\Big((x,\alpha),(y,\beta)\Big):=\beta(x)-\alpha(y).
\end{equation*}

The next lemma establishes when $\big(\cott(\g),\cro_\cott,\w_\cott\big)$ is indeed a symplectic Lie algebra. 

\begin{lemma}\label{lemsymextens}
With the notations above, the vector space $\cott(\g)$ endowed with $\cro_\cott$ is a Lie algebra if and only if $\Gamma:\g\to\gl(\g)$ is a linear representation, meaning that:
\begin{equation}\label{eq:baseH}
\big[\Gamma_x,\Gamma_y\big](z)=\Gamma_{[x,y]}(z),
\end{equation}
for any $x,y,z\in\g$. In that case, the Lie algebra $\big(\cott(\g),\cro_\cott\big)$ endowed with $\w_\cott$ is a symplectic Lie algebra.
\end{lemma}

\begin{proof}
If \eqref{eq:baseH} holds, then one can easily check that $\Gamma^*:\g\to\gl(\g^*),\,x\mapsto\Gamma^*_x$ is a linear representation. It follows that $\big(\cott(\g),\cro_\cott\big)$ is exactly the semi-direct product of the Lie algebra $(\g,\cro)$ and the abelian Lie algebra $\g^*$. Consequently, $\cro_\cott$ defines a Lie bracket on $\cott(\g)$. Conversely, if $\big(\cott(\g),\cro_\cott\big)$ is a Lie algebra, then the following Jacobi identity:
\begin{equation*}
\Big[(x,0),\big[(y,0),(0,\alpha)\big]_\cott\Big]_\cott-\Big[(y,0),\big[(x,0),(0,\alpha)\big]_\cott\Big]_\cott=\Big[\big[(x,0),(y,0)\big]_\cott,(0,\alpha)\Big]_\cott
\end{equation*}
holds for any $x,y\in\g$, and $\alpha\in\g^*$, which yields \eqref{eq:baseH}. Finally, to check that $\w_\cott$ satisfies \eqref{cocy}, it is enough, since all other types of triples give zero directly, to consider triples with two entries in $\g\times\{0\}$ and one in $\{0\}\times\g^*$. More precisely, for $x,y\in\g$ and $\alpha\in\g^*$, we compute:
\begin{eqnarray*}
\w_\cott\Big(\big[(x,0),(0,\alpha)\big]_{\cott},(y,0)\Big)+\w_\cott\Big((x,0),\big[(y,0),(0,\alpha)\big]_\cott\Big)&=&-\Gamma^*_x(\alpha)(y)+\Gamma^*_y(\alpha)(x)\\
&=&\alpha\big(\Gamma_x(y)-\Gamma_y(x)\big)\\
&=&\alpha\big(\el_x(y)-\el_y(x)\big)\\
&=&\alpha([x,y])\\
&=&\w_\cott\Big(\big[(x,0),(y,0)\big]_{\cott},(0,\alpha)\Big).
\end{eqnarray*}
Thus, $\big(\cott(\g),\cro_\cott,\w_\cott\big)$ is a symplectic Lie algebra.
\end{proof}

\begin{remark}
The symplectic Lie algebra $\big(\cott(\g),\cro_\cott,\w_\cott\big)$ obtained in Lemma \ref{lemsymextens} will be called the \textit{split cotangent extension} of $(\g,\cdot)$.
\end{remark}

Let us compute the natural symplectic product of $\big(\cott(\g),\cro_\cott,\w_\cott\big)$.

\begin{lemma}
Assume that $\Gamma:\g\to\gl(\g)$ is a linear representation. Then, the natural symplectic product of $\big(\cott(\g),\cro_\cott,\w_\cott\big)$, denoted by $\widehat{\ls}:\cott(\g)\times\cott(\g)\to\cott(\g)$, is defined as follows:
\begin{equation}\label{natcot}
\widehat{\ls}_{(x,\alpha)}\big((y,\beta)\big):=\Big(\el_x(y),\el^*_x(\beta)-\left(\lc_y\right)^*(\alpha)\Big),
\end{equation}
for any $(x,\alpha),(y,\beta)\in\cott(\g)$.
\end{lemma}

\begin{proof}
For $x,y\in\g$ and $\alpha,\beta\in\g^*$, write $(z,\gamma):=\widehat{\ls}_{(x,\alpha)}\big((y,\beta)\big)$. We determine \(z\) and \(\gamma\) by evaluating \eqref{LSS} on two types of elements. For $\xi\in\g^*$, we compute:
\begin{equation*}
\xi(z)=\w_\cott\Big((z,\gamma),(0,\xi)\Big)\overset{\eqref{LSS}}{=}\tfrac{1}{3}\,\xi\big(\Gamma_x(y)+[x,y]\big)\,=\,\tfrac{1}{3}\,\xi\Big(3\el_x(y)\Big)\,=\,\xi\big(\el_x(y)\big).
\end{equation*}
Hence, $z=\el_x(y)$. Similarly, for $z'\in\g$, we have:
\begin{eqnarray*}
\gamma(z')&=&-\,\w_\cott\Big((z,\gamma),(z',0)\Big)\\
&\overset{\eqref{LSS}}{=}&\tfrac{1}{3}\,\alpha\big(\Gamma_{z'}(y)\big)-\tfrac{1}{3}\,\beta\big([x,z']\big)-\tfrac{1}{3}\,\beta\big(\Gamma_x(z')\big)+\tfrac{1}{3}\,\alpha\big(\Gamma_y(z')\big)\\
&=&\tfrac{1}{3}\,\alpha\Big(\Gamma_{z'}(y)+\Gamma_y(z')\Big)-\beta\big(\el_x(z')\big)\\
&=&\alpha\big(\lc_y(z')\big)-\beta\big(\el_x(z')\big).
\end{eqnarray*}
Therefore, the equality \eqref{natcot} follows.
\end{proof}

The following theorem gives a necessary and a sufficient condition for the flatness of $\big(\cott(\g),\cro_\cott,\w_\cott\big)$.

\begin{theorem}\label{prop:criterion}
Let $(\g,\cdot)$ be a left-symmetric algebra such that $\Gamma:\g\to\gl(\g),\,x\mapsto\Gamma_x:=\el_x+\lc_x$ is a linear representation. Then, the split cotangent extension $\big(\cott(\g),\cro_\cott,\w_\cott\big)$ of $(\g,\cdot)$ is flat if and only if
\begin{equation}\label{eq:baseM}
\Gamma_x\big(y\bullet z\big)=\el_x(y)\bullet z+y\bullet\el_x(z),\qquad\forall\,x,y,z\in\g.
\end{equation}
\end{theorem}

\begin{proof}
Assume that $\big(\cott(\g),\cro_\cott,\w_\cott\big)$ is flat, meaning that $\ls:\cott(\g)\to\gl\big(\cott(\g)\big),\,(x,\alpha)\mapsto\widehat{\ls}_{(x,\alpha)}$ is a linear representation. For $x,y\in\g$ and $\alpha\in\g^*$, we compute:
\begin{equation}\label{hh1}
\Big[\widehat{\ls}_{(0,\alpha)},\widehat{\ls}_{(x,0)}\Big]\big((y,0)\big)\overset{\eqref{natcot}}{=}\Big(0,\alpha\ro\lc_{x\cdot y}\Big)+\Big(0,\alpha\ro\lc_y\ro\el_x\Big),
\end{equation}
whereas
\begin{equation}\label{hh2}
\widehat{\ls}_{\big[(0,\alpha),(x,0)]_\cott}\big((y,0)\big)\,=\,\Big(0,\alpha\ro\Gamma_x\ro\lc_y\Big).
\end{equation}
Thus, by identifying \eqref{hh1} with \eqref{hh2} and evaluating at $z\in\g$, we obtain that:
\begin{equation*}
\alpha\Big((x\cdot y)\bullet z+y\bullet(x\cdot z)\Big)=\alpha\Big(\Gamma_x\big(y\bullet z\big)\Big).
\end{equation*}
Since $\alpha$ was arbitrary, this proves \eqref{eq:baseM}. Conversely, assume that \eqref{eq:baseM} holds and let us show that $\widehat{\ls}:\cott(\g)\to\gl\big(\cott(\g)\big)$ is a linear representation. Since the representation identity \eqref{eq:flat} is bilinear in its arguments, it suffices to check the pairs $\big\{(x,0),(y,0)\big\},\big\{(0,\alpha),(0,\beta)\big\},\big\{(x,0),(0,\alpha)\big\}$ for $x,y\in\g$ and $\alpha,\beta\in\g^*$. For the pair $\big\{(x,0),(y,0)\big\}$, the equality 
\begin{equation*}
\Big[\widehat{\ls}_{(x,0)},\widehat{\ls}_{(y,0)}\Big]=\widehat{\ls}_{\big[(x,0),(y,0)]_\cott}
\end{equation*}
follows from the facts that $\el:\g\to\gl(\g),\,x\mapsto\el_x$ and $\el^*:\g\to\gl(\g^*),\,x\mapsto\el^*_x$ are linear representations. For the pair $\big\{(0,\alpha),(0,\beta)\big\}$, both $\widehat{\ls}_{(0,\alpha)}\ro\widehat{\ls}_{(0,\beta)}$ and $\widehat{\ls}_{(0,\beta)}\ro\widehat{\ls}_{(0,\alpha)}$ vanish, because each $\widehat{\ls}_{(0,\alpha)}$ maps $\g\times\{0\}$ into $\{0\}\times\g^*$ and vanishes on $\{0\}\times\g^*$. Since $\big[(0,\alpha),(0,\beta)\big]_\cott=0$, the flatness identity holds for this pair. It remains to consider the pair $\big\{(x,0),(0,\alpha)\big\}$. It clear that both $\big[\widehat{\ls}_{(0,\alpha)},\widehat{\ls}_{(x,0)}\big]$ and $\widehat{\ls}_{\big[(0,\alpha),(x,0)]_\cott}$ vanish on $\{0\}\times\g^*$. Moreover, on $\g\times\{0\}$, using \eqref{hh1}, \eqref{hh2}, and \eqref{eq:baseM}, we can conclude that they are equal. In summary, we have shown that the split cotangent extension $\big(\cott(\g),\cro_\cott,\w_\cott\big)$ is flat.
\end{proof}

\section{The sharpness of the bound}\label{sec:small}

The purpose of this section is to construct an example of a flat symplectic Lie algebra of nilpotency class equal to four, and hence finishing the proof of our main result.\vspace{2mm}

Let $\g_0:=\g_1\oplus\g_2\oplus\g_3\oplus\g_4$ be a $9$-dimensional vector space, where
\[
\g_1=\Span_\rel\{x,y\},\quad \g_2=\Span_\rel\{a,b,d\},\quad
\g_3=\Span_\rel\{e,p,q\},\quad \g_4=\R z.
\]
We endow $\g_0$ with the product $\el:\g_0\times\g_0\to\g_0$ defined by the following multiplication table, where the row is the left argument. Blank entries are zero, as are the omitted rows and columns.
\[
\setlength{\arraycolsep}{6pt}
\begin{array}{c|rrrrrrr}
	&x&y&a&b&d&e&p\\ \hline
	x&a&b&&3q&-3p&&-z\\
	y&d&&3p-3q&&&-z&\\
	a&3e&-5p+4q&&5z&-4z&&\\
	b&-2p+q&&-2z&&&&\\
	d&4p-2q&&z&&&&\\
	p&z&&&&&&\\
	q&z&&&&&&
\end{array}
\]
For example, $\el_x(y)=b,\,\el_y(x)=d$, and $\el_b(a)=-2z$. Keeping in mind the notations introduced in the previous section, we have:

\begin{proposition}
The vector space $\g_0$ endowed with $\el$ is a left-symmetric algebra, and $\Gamma:\g_0\to\gl(\g_0)$ is a linear representation. Moreover, the split cotangent extension $\big(\cott(\g_0),\cro_\cott,\w_\cott\big)$ is an $18$-dimensional flat symplectic Lie algebra of nilpotency class four. In fact,
\begin{equation}\label{non3step}
\ad_{(x,0)}^\cott\ro\ad_{(x,0)}^\cott\ro\ad_{(x,0)}^\cott\big((y,0)\big)=-18(z,0).
\end{equation}
\end{proposition}

\begin{proof} First, notice that we have $\el(\g_i,\g_j)\subseteq\g_{i+j}$ for $i,j\in\{1,\ldots,4\}$ with $\g_{k}=\{0\}$ if $k\geqslant 5$. A finer grading keeps track of the numbers of occurrences of $x$ and $y$ separately. Every nonzero multiplication in the table adds the following bidegrees.
	\[
	\setlength{\arraycolsep}{4pt}
	\begin{array}{c|ccccccc}
		\text{basis vectors}&x&y&a&b,d&e&p,q&z\\ \hline
		\text{bidegree}&(1,0)&(0,1)&(2,0)&(1,1)&(3,0)&(2,1)&(3,1)
	\end{array}
	\]
For instance, since the bidegree of $x$ plus that of $y$ is $(1,0)+(0,1)=(1,1)$, both $b=\el_x(y)$ and $d=\el_y(x)$ have bidegree $(1,1)$. Similarly, $q=\tfrac{1}{3}\el_x(b)$ has bidegree $(2,1)=(1,0)+(1,1)$ and $z=-\tfrac{1}{4}\el_a(d)$ has bidegree $(3,1)=(2,0)+(1,1)$. In particular, the commutator of $\el$, i.e., \eqref{comutato}, the commutative product "$\,\bullet\,$" and the operator $\Gamma:=\el+\lc$ respect the same bidegrees. Every term of \eqref{eq:flat}, \eqref{eq:baseH}, and \eqref{eq:baseM} has bidegree equal to the sum of the three input bidegrees. Since trilinearity reduces the check to basis triples, the only possible
output bidegrees are $(3,0),(2,1),(3,1)$. Their input triples, up to permutation, are respectively:
\[
(x,x,x),\quad (x,x,y),\quad
(x,x,b),\quad (x,x,d),\et (x,y,a).
\]
For $\rho\in\{\el,\Gamma\}$ let us check that
\begin{equation}\label{lesteq}
\rho_u\ro\rho_v(w)-\rho_v\ro\rho_u(w)=\rho_{\rho_u(v)}(w)-\rho_{\rho_v(u)}(w).
\end{equation}
Since this identity is skew-symmetric in $u,v$, the triple $(x,x,x)$ drops out. A triple with two equal arguments gives one case, and $(x,y,a)$ gives three, according to the choice of the last argument. This leaves six cases for each operator family. For example, $\LS_x\ro\LS_y(x)=\el_x(d)=-3p$ and
$\LS_y\ro\LS_x(x)=\el_y(a)=3p-3q$. The other side is
$\LS_{b}(x)-\el_d(x)=(-2p+q)-(4p-2q)=-6p+3q$. For a check involving $\Gamma$, consider the triple $(x,y,a)$.
The multiplication table gives
\[
\Gamma_y(a)=p-2q,\quad \Gamma_x (a)=3e,\quad
\Gamma_x (p)=-z,\quad\Gamma_x (q)=z,\et\Gamma_y (e)=-2z.
\]
Hence, $[\Gamma_x,\Gamma_y](a)=-3z-(-6z)=3z$. Independently, $\Gamma_b (a)=2(-2z)+5z=z$ and $\Gamma_d(a)=2z-4z=-2z$, so the equality \eqref{lesteq} follows for the triple $(x,y,a)$. The table displays all the six cases. Note that, in each row the last column is the difference of the two preceding columns.
\[
\renewcommand{\arraystretch}{1.12}
\begin{array}{c|c|r|r|r}
	\rho&(u,v,w)&\rho_u\ro\rho_v(w)&\rho_v\ro\rho_u(w)&\rho_{\rho_u(v)}(w)-\rho_{\rho_v(u)}(w)\\ \hline
	\LS &(x,y,x)&-3p&3p-3q&-6p+3q\\
	&(x,y,a)&-3z&0&-3z\\
	&(x,a,y)&5z&5z&0\\
	&(x,b,x)&2z&-2z&4z\\
	&(x,d,x)&-4z&z&-5z\\
	&(y,a,x)&-3z&-4z&z\\ \hline
	\Gamma &(x,y,x)&-6p+3q&3p-6q&-9p+9q\\
	&(x,y,a)&-3z&-6z&3z\\
	&(x,a,y)&12z&9z&3z\\
	&(x,b,x)&9z&3z&6z\\
	&(x,d,x)&-9z&-6z&-3z\\
	&(y,a,x)&-12z&-6z&-6z
\end{array}
\]
The first block proves that $\el$ is left-symmetric. In particular, the commutator is a Lie bracket. The second block verifies the representation identity \eqref{eq:baseH}.  For \eqref{eq:baseM}, the two sides are symmetric in their last two arguments. Therefore, the five types of triples above give respectively $1,2,2,2,3$ choices for the first argument. For these ten cases the sum of the middle columns must equal the last column.
\[
\renewcommand{\arraystretch}{1.12}
\begin{array}{c|r|r|r}
	(u,v,w)&\el_u(v)\bullet w&v\bullet\el_u(w)&\Gamma_u(v\bullet w)\\ \hline
	(x,x,x)&3e&3e&6e\\
	(x,x,y)&-2p+q&-2p+4q&-4p+5q\\
	(y,x,x)&p-2q&p-2q&2p-4q\\
	(x,x,b)&3z&3z&6z\\
	(b,x,x)&z&z&2z\\
	(x,x,d)&-3z&0&-3z\\
	(d,x,x)&-2z&-2z&-4z\\
	(x,y,a)&3z&0&3z\\
	(y,x,a)&-3z&-3z&-6z\\
	(a,x,y)&-3z&4z&z
\end{array}
\]
For instance, in the row $(x,x,y)$, the two summands are
$a\bullet y=-2p+q$ and $x\bullet b=-2p+4q$. On the other side,
\[
\Gamma_x(x\bullet y)=\Gamma_x(b+d)
=2(3q-3p)+(-2p+q)+(4p-2q)=-4p+5q.
\]
Thus \eqref{eq:baseM} holds. Theorem \ref{prop:criterion} now gives the flatness of $\big(\cott(\g_0),\cro_\cott,\w_\cott\big)$. Finally, the commutator in $\g_0$ has the three successive values
\[
[x,y]=b-d,\qquad \big[x,b-d\big]=9p,\qquad \big[x,9p\big]=-18z.
\]
This proves \eqref{non3step}, and in particular $\mathcal{C}^3\big(\cott(\g_0)\big)\neq \{0\}$.
\end{proof}\vspace{2mm}

\textbf{Conflicts of interest}. The authors declare that they have no competing interests.

\textbf{Funding.} The authors received no financial support for this work.

\textbf{Data availability.} Not applicable to this work.


\end{document}